\documentclass[11pt]{amsart}
\usepackage{esint}
\usepackage{amsfonts,latexsym,amsthm,amssymb,amsmath,amscd,euscript}
\usepackage[alphabetic,msc-links,bibtex-style,nobysame]{amsrefs}
\makeatletter
\def\bibtex@style{amsrn}
\makeatother
\BibSpec{collection.article}{%
    +{}  {\PrintAuthors}                {author}
    +{.} { }                            {title}
    +{.} { }                            {part}
    +{:} { }                            {subtitle}
    +{.} { \PrintContributions}         {contribution}
    +{.} { \PrintConference}            {conference}
    +{.} { \PrintBook}                  {book}
    +{.} { In: }                         {booktitle}
    +{,} { pages~}                      {pages}
    +{.} { }                            {publisher}
    +{,} { }                            {address}
    +{,} { \PrintDateB}                 {date}
    +{.} { \PrintTranslation}           {translation}
    +{.} { Reprinted in \PrintReprint}  {reprint}
    +{.} { }                            {note}
    +{.} {}                             {transition}
}

\usepackage{stackengine}
\usepackage{framed}
\usepackage{xfrac}
\usepackage[makeroom]{cancel}
\usepackage{faktor}
\usepackage{braket}

\usepackage{pgf}
\usepackage{tikz}
\usepackage{tikz-cd}
\usepackage{pgfplots}
\pgfplotsset{compat=1.17}
\usepgfplotslibrary{fillbetween}

\usetikzlibrary{arrows,matrix,calc,positioning,decorations.pathreplacing,patterns,knots}

\usepackage{mathrsfs}

\definecolor{wrwrwr}{rgb}{0.3803921568627451,0.3803921568627451,0.3803921568627451}
\definecolor{rvwvcq}{rgb}{0.08235294117647059,0.396078431372549,0.7529411764705882}
\definecolor{mblue}{rgb}{0.2,0.3,0.8}
\definecolor{morange}{rgb}{1,0.5,0}
\definecolor{mgreen}{rgb}{0.1,0.4,0.2}
\definecolor{mred}{rgb}{0.5,0,0}
\definecolor{ForestGreen}{RGB}{34,139,34}

\usepackage{float}
\usepackage{lmodern}
\usepackage{supertabular}
\usepackage{verbatim}
\usepackage{enumerate}
\usepackage{stmaryrd}
\usepackage{bbm}
\usepackage{mathtools}
\usepackage[nopatch=footnote]{microtype}
\usepackage{setspace}
\usepackage{url}

\usepackage[hmargin=1in,vmargin=1in]{geometry}
\usepackage{graphicx}
\usepackage{subcaption}

\usepackage{hyperref}
\hypersetup{
    colorlinks=true,
    citecolor=ForestGreen,
    linkcolor=blue,
    urlcolor=black,
    linkbordercolor={1 0 0}
}

\newtheorem{theorem}{Theorem}[section]
\newtheorem*{theorem*}{Theorem}
\newtheorem{lemma}[theorem]{Lemma}
\newtheorem{proposition}[theorem]{Proposition}

\newtheorem*{corollary*}{Corollary}

\newcommand{\ve}{\varepsilon}
\newcommand{\mr}[1]{{\rm #1}}

\newcommand{\cE}{\mathcal{E}}

\newcommand{\cG}{\mathcal{G}}

\newcommand{\cL}{\mathcal{L}}

\newcommand{\bC}{\mathbb{C}}

\newcommand{\bE}{\mathbb{E}}

\newcommand{\bP}{\mathbb{P}}

\newcommand{\bR}{\mathbb{R}}
\newcommand{\bS}{\mathbb{S}}

\newcommand{\bZ}{\mathbb{Z}}

\newcommand{\nc}{\newcommand}

\nc{\on}{\operatorname}
\nc{\p}{\partial}
\nc{\ol}{\overline}
\nc{\ul}{\underline}
\nc{\pa}{\partial}

\nc{\pb}{\partial_b}
\nc{\pc}{\partial_c}
\nc{\pd}{\partial_d}
\nc{\pe}{\partial_e}
\nc{\pf}{\partial_f}
\nc{\pg}{\partial_g}
\nc{\ph}{\partial_h}
\nc{\pari}{\partial_i}
\nc{\pj}{\partial_j}
\nc{\pk}{\partial_k}
\nc{\pl}{\partial_l}
\nc{\pell}{\partial_\ell}
\nc{\parm}{\partial_m}
\nc{\pn}{\partial_n}
\nc{\po}{\partial_o}
\nc{\pp}{\partial_p}
\nc{\pq}{\partial_q}
\nc{\pr}{\partial_r}
\nc{\ps}{\partial_s}
\nc{\pt}{\partial_t}
\nc{\pu}{\partial_u}
\nc{\pv}{\partial_v}
\nc{\pw}{\partial_w}
\nc{\px}{\partial_x}
\nc{\py}{\partial_x}
\nc{\pz}{\partial_z}

\nc{\Spec}{\mr{Spec}}

\nc{\sn}{\mr{sn}}
\nc{\cn}{\mr{cn}}
\nc{\dn}{\mr{dn}}

\numberwithin{equation}{section}

\allowdisplaybreaks

\makeatletter

\def\@tocline#1#2#3#4#5#6#7{%
    \relax
    \ifnum #1>\c@tocdepth
    \else
        \par
        \addpenalty\@secpenalty
        \addvspace{#2}%
        \begingroup
            \hyphenpenalty\@M
            \@ifempty{#4}{%
                \@tempdima
                \csname r@tocindent\number#1\endcsname
                \relax
            }{%
                \@tempdima#4\relax
            }%
            \parindent\z@
            \leftskip#3\relax
            \advance\leftskip\@tempdima\relax
            \rightskip\@pnumwidth plus4em
            \parfillskip-\@pnumwidth
            #5%
            \leavevmode
            \hskip-\@tempdima
            #6%
            \nobreak
            \leaders\hbox to .65em{\hss.\hss}\hfill
            \nobreak
            \hbox to\@pnumwidth{\@tocpagenum{#7}}%
            \par
        \endgroup
    \fi
}

\renewcommand{\l@section}
    {\@tocline{1}{2pt}{0pt}{}{\bfseries}}

\renewcommand{\l@subsection}
    {\@tocline{2}{0pt}{1.5em}{3.2em}{}}

\renewcommand{\l@subsubsection}
    {\@tocline{3}{0pt}{4.7em}{3.8em}{}}

\makeatother

\title[Diameter collapse of nearly Einstein $4$-manifolds]{Diameter collapse of nearly Einstein $4$-manifolds}
\date{\today}

\author[Benjy Firester]{Benjy Firester}
\address{Department of Mathematics, MIT
\newline {\href{mailto:benjyfir@mit.edu}{benjyfir@mit.edu}}}

\begin{document}

\begin{abstract}
We construct a sequence of Riemannian manifolds $(M_N^4, g_N)$ satisfying $2 < \mathrm{Ric}(M_N) < 4$ such that $\mathrm{diam}(M_N, g_N) \to 0$.
The closure with respect to the Gromov-Hausdorff metric of manifolds with uniformly positive and bounded Ricci curvature therefore contains the singleton point, and any neighborhood of it contains infinitely many homeomorphism types with unbounded topology.
\end{abstract}

\maketitle

\section{Introduction}

A key study in Riemannian geometry is to classify the metric limits of manifolds $(M^n_N, g_N)$ satisfying curvature constraints.
The classical Myers theorem~\cite{SBMyers} states that if $\mr{Ric}_g \geq (n-1)k > 0$, then $\mr{diam}(M_N) \leq \frac{\pi}{\sqrt{k}}$ is uniformly bounded.
If we assume a two-sided Ricci bound $0 < a \leq \mr{Ric}_g \leq b < \infty$, then up to dimension $n = 3$, there exists a lower bound $c \leq \mr{diam}(M_N)$ as well for $c = c(a,b)$.
Up through dimension three, the Ricci curvature determines the full curvature tensor, so such bounds imply uniform upper and lower bounds on  the sectional curvature, which then lend much stronger estimates to control distances.
Such manifolds with sufficiently small diameter would, by Gromov's almost flat manifold theorem~\cites{Gro,Ruh}, be finitely covered by nilmanifolds, but this would contradict the finiteness of their fundamental group by Myers' theorem.
It is a natural question whether or not this holds in higher dimensions.
This can be viewed as an \textit{inverse Myers theorem}, providing a lower diameter bound from the upper Ricci curvature bound.
We construct a sequence of four-dimensional manifolds with uniformly positive Ricci curvature collapsing to a point, contradicting a general such inverse result.

\begin{theorem}\label{thm:weakCounterExample}
    There exist smooth, closed manifolds $(M^4_N, g_N)$ such that $2 < \mr{Ric}_{g_N} < 4$ and $\mr{diam}(M_N,g_N) \to 0$.
\end{theorem}

Each $M_N \cong \#^{3N-1}(\bS^2 \times \bS^2)$ is formed by adding more topology, and with it, concentration of curvature. 
Blow-up of the curvature is necessary for any such collapsing sequence.
In~\cite{ozuch}*{Theorem 7.1}, Ozuch produced positive Einstein metrics on $\#^k (\bS^2 \times \bS^2)$ and $k\bC\bP^2 \# (2k+1)\ol{\bC\bP}^2$ which collapse to a disk as $k\to\infty$.
In particular, their diameters remain uniformly bounded away from zero. 
It is a conjecture of Collins-Jafferis-Vafa-Xu-Yau~\cite{TristanYauConj}*{Conjecture 1} that, in dimension four, the diameter is uniformly lower bounded among all Einstein manifolds with $\mr{Ric} = 3$. 
While our examples do not contradict this, they indicate that such degenerations may still occur in the Einstein case.
In the presence of additional, more rigid, algebraic structure, such as the K\"ahler-Einstein case or Sasaki-Einstein cases, such a bound exists~\cites{TristanYauConj,TristanPersonal}. 

The seminal works of Cheeger-Colding~\cites{CC,CCII,CCIII} developed a fundamental theory describing the metric limits of manifolds with Ricci curvature bounds.
Their {\oe}uvre entailed a structure theory for the singular sets of such limits and, in particular, showed that the singular set of the limit of a non-collapsing sequence has codimension at least two.
The codimension-four case can be realized explicitly by limits of four-dimensional Einstein manifolds, for instance, the two monopole Gibbons-Hawking metric~\cites{GHmulti,EH} converging to $\bR^4/\bZ_2$ under rescaling. 
In addition, Cheeger-Colding showed that, for non-collapsing Einstein metrics, the convergence of the metric is $C^\infty$ away from the singularities.
In the non-collapsing case with two-sided Ricci bounds, the breakthrough of Cheeger-Naber~\cite{CN} proved the sharp codimension of four for singularities.
Far less theory and fewer structural results are known in the collapsing case, and examples like these indicate a general theory requires new techniques.

The construction in Theorem~\ref{thm:weakCounterExample} involves examples that display several interesting features:
\begin{enumerate}[$(i)$]
    \item The manifolds collapse even after rescaling the diameter to one: since $b_2(M_N) = 6N-2$, while the rescaled Ricci curvatures tend uniformly to zero, a uniform lower bound on the volume would contradict the finiteness theorem of Cheeger and Naber~\cite{CN}*{Theorem 1.12}.

    \item At either scale, the Chern-Gauss-Bonnet formula~\cite{Chern} gives $\int_{M_N} |\textup{Rm}|^2 \, dV \to \infty$.
    In our case, this follows from the growth of the Euler characteristic $\chi(M_N) = 6N$; the Chern-Gauss-Bonnet formula gives
    \begin{equation}\label{eqn:CGB}
        \int_M (|\mr{Rm}|^2 - 4|\mr{Ric}|^2 + R^2)\,dV = 32 \pi^2 \chi(M).
    \end{equation}
    By $(i)$ and the uniform bound on the Ricci curvature, the integral $\int_{M_N}(4|\mr{Ric}|^2-R^2)\,dV$ is $o(1)$, giving $192\pi^2N+o(1)$ for the curvature integral.
    Relatedly, Cheeger-Tian~\cite{CT}*{Theorem 0.1} showed that on sufficiently collapsed Einstein four-manifolds with bounded Einstein constant and $L^2$ curvature tensor, almost all the curvature must concentrate in finitely many balls.

    \item The fibered fundamental group has rank zero.
    The manifolds $M_N$ collapse to a point, so $B_{\delta}(p) = M_N$ is simply connected for any fixed $\delta>0$, and $N$ sufficiently large.
    A uniform positive lower bound on the conjugate radius would imply, by the regularity theorem of Naber and Zhang~\cite{NZ}*{Theorem 1.1}, maximal rank four in our situation.
    In dimensions two and three, $0<\mr{Ric} \leq b$ implies that $\mr{sec} \leq b$. 
    Therefore, we have a Hessian comparison which shows that the conjugate radius is at least $\frac{\pi}{\sqrt{b}}$.
    Our examples show that there cannot be a uniform bound on the conjugate radius from only distance and Ricci curvature bounds.
\end{enumerate}

\subsection{Outline}
Let us briefly outline the construction and its motivation.
We seek to produce a sequence of $(M_N, g_N)$ such that $a \leq \mr{Ric}_{g_N} \leq b$ uniformly with diameters $d_N \to 0$.
It is more convenient to work on a fixed diameter scale, so we may rescale $g_N$ so that $(M_N, \tilde{g}_N)$ has diameter $1$ and $a d_N^2 \leq \mr{Ric}(\tilde{g}_N) \leq bd_N^2$, for a sequence of $d_N \downarrow 0$.
To measure the discrepancy between the curvature and a small constant $\lambda$, we consider the quantity
\begin{equation}\label{eqn:RicError}
\cE_\lambda(g) :=\lambda^{-1} \sup_M |\mr{Ric}_g - \lambda |_{\mr{Op},g} 
\end{equation}
measuring the difference of the Ricci curvature to the constant $\lambda$ using the operator norm with respect to $g$.
We will construct a sequence of metrics $\tilde{g}_N$ with the property
\[
\cE_\lambda(\tilde{g}_N) < \tfrac{1}{3}\qquad \text{and} \qquad \mr{diam}(M_N, \tilde{g}_N) \asymp 1
\]
as $\lambda \downarrow 0$ along the sequence. 
Rescaling to $g_N := \frac{\lambda}{3} \tilde{g}_N$, we then find
\[
\|\mr{Ric}_{g_N} - 3\|_{L^\infty} = 3 \cE_\lambda(\tilde{g}_N)\qquad \text{and}\qquad \mr{diam}(M_N,g_N) = \textstyle{\sqrt{\tfrac{\lambda}{3}}} \, \mr{diam}(M_N,\tilde{g}_N) \to 0.
\]
Thus, the manifolds $(M_N, \tilde{g}_N)$ are approximately Ricci-flat, with diameters uniformly comparable to $1$.

An initial approximation of such a sequence would consist of Ricci-flat metrics, which we will perturb to increase the Ricci curvature globally in a controlled manner to be closer to $\lambda > 0$. 
However, there is an obstruction to this procedure at first order: if we take a Ricci-flat metric $e$ and a variation $H$, then
\[
\mr{Tr}_e D \mr{Ric}_e(H) = \mr{div}_e(\mr{div}_e H - d\mr{Tr}_e H)
\]
which integrates to 0 on a closed manifold.
We therefore cannot have a smooth perturbation which makes the Ricci curvature positive to first order.
To compensate for this fact, in the construction of Theorem~\ref{thm:weakCounterExample}, we introduce some singularities to absorb the boundary integral.

The simplest singularities we can introduce are orbifolds.
At an isolated orbifold point in dimension four, a perturbation with $|\nabla H| = O(r^{-1})$ contributes at most $O(r^2)$ to the boundary integral; see, for example, the Kummer construction considered by Brendle and Kapouleas~\cite{BK}.
In particular, a logarithmic singularity at such a point does not suffice.
Motivated by the codimension phenomena considered in~\cite{CC}, we observe that, in codimension two, the boundary area is of order $r$. 
Hence, a logarithmic term can contribute a non-zero flux via $\partial_r \log r = r^{-1}$.
On our base manifold, each circle has length $2$ and cone angle $\pi$, so $\int_{ \{ r = \delta\} } \p_r \log r \, dA = 2\pi$ around each circle.

The simplest remaining example is an orbifold-type singularity along a circle in a three-dimensional base manifold.
This modification is also related to the work in~\cite{BK}*{\S 3}, though dimensional modifications are required.
In our situation, we can modify the Ricci curvature in the normal directions of the circle using the Green's function of the flat two-torus.
Concretely, if $\Psi_i$ denotes the Green's function under pullback and $e_i = e - dx_i^2$, for a circle in the $x_i$-direction, we obtain
\[
- \Delta_e \Psi_i = 2\pi  \qquad  \implies \qquad D \textup{Ric}_e [ 2 \Psi_i e_i] = 2 \pi e_i.
\]
Moreover, since $\sum_i e_i = 2e$ for three pairwise orthogonal directions, the sum of the three variations gives the same curvature in every direction.
With the normalization in~\eqref{eqn:FHinitial}, we obtain $D\mr{Ric}_e[H^0]=12\pi e$ and $-\Delta_e F^0=6\pi$, as required by~\eqref{eqn:CGualphaH}.

To carry out this construction in its simplest form, we consider a set of three circles forming the Borromean rings in $\bS^3$, with one family of parallel lifts in each of the three coordinate directions~\cite{Borr}*{\S 2}.
Consequently, the base manifold, before surgically introducing topology, will be denoted $X \cong \bS^3 \times \bS^1$ with three orbifold singularities at two-tori. 
To carry out the construction, we take an initial orbifold $B$ with singular set $\bigsqcup_{i=1}^3\bS^1$ consisting of three circles with cone angle $\pi$, so the local model is given by $dt^2 + dr^2 + r^2 d\theta^2$ for $\theta \in [0,\pi)$. 
We will take a product $B \times \bS^1$ and remove a neighborhood of each singular torus $C_i \times \bS^1$ and glue in a smooth filling, which contains $N$ distinguished copies of $\bS^2 \times D^2$. 
Thus, we will produce $M_N \cong \#^{3N-1} (\bS^2 \times \bS^2)$.
The three main steps of this construction are as follows:
\begin{enumerate}[$(i)$]
    \item Away from the singularities, the base metric on $B$ is flat and we will perturb the product metric to attain positive Ricci curvature of order $\lambda \sim \frac{1}{\sqrt{\log N}}$. 
    \item Near the singularities, we glue in Ricci-flat metrics with large curvature given by the periodic version of the Riemannian Schwarzschild metric described by Myers~\cite{Myers} and Korotkin-Nicolai~\cite{KN}. 
    \item Along this filling, we will provide a separate perturbation to similarly raise the Ricci curvature to a positive quantity of order $\lambda$ while maintaining this property throughout the gluing region.
\end{enumerate}
 The matching of the two metrics will determine the relationship between the near-zero quantities $N^{-1}$ and $\lambda \approx \mr{Ric}$, both of which vanish as $N \to \infty$.
Geometrically, $\alpha$ will be the proportion of the axis $\{\rho = 0\}$ occupied by the rods in the periodic Schwarzschild metric; cf.~Section~\ref{sec:MKN}. 
The key property will be that, at scale $\mr{Ric} \sim \lambda$, the diameters of the base metric and the fillings are all uniformly bounded.
Therefore, upon rescaling back to $\mr{Ric} \approx 3$, the diameter must collapse.

\smallskip
\noindent\textbf{Acknowledgments:} I would like to thank Tristan Collins and Toby Colding for introducing me to this problem and field as well as for countless insightful conversations.
Additional gratitude for several discussions is due to Chao Li related to collapsing manifolds and minimal surfaces and to Tristan Ozuch on four-dimensional Einstein metrics and gluing constructions.
Thanks to Raphael Tsiamis for input on a preliminary draft of this paper. 
BF recognizes support from a Simons dissertation fellowship, a Citadel GQS fellowship, and a MathWorks fellowship.

\smallskip
\noindent\textbf{AI usage statement:} We began working on this problem in early 2023, initially towards proving the conjecture that a uniform lower bound existed.
We developed extensive computations, examples, and estimates as well as a general structural picture that any counter-example must involve dimension two orbifold singularities. 
We anticipated that, if such a counterexample existed, its construction would require perturbing the interior to be Ricci-positive, while gluing in Ricci-positive fillings at the singularities.
Following the recent work of~\cite{ozuch}, we realized that such a construction would indeed be possible by instead gluing in Ricci-flat models with greater topology and curvature given by the Myers-Korotkin-Nicolai metrics and then simultaneously perturbing both the filling and the interior to have small positive Ricci curvature.
ChatGPT helped with many of the gluing computations of Propositions~\ref{prop:fillMeUp} and~\ref{prop:PosRicci}, including helpful simplifications to the proofs.

\section{Background manifold and gluing regions}\label{sec:background}
We now construct the manifold $M_N$ and describe the various regions for the gluing.
Let $B := [0,1]^3 /\sim$ where we identify $(x_1,x_2, x_3) \sim (x_1, 1-x_2, x_3)$ when $x_3 = 0,1$ as well as the two other cyclic permutations of this relation.
The resulting $B \cong \bS^3$ has three singular circles $C_i$, each of length $2$.
We can realize $C_1$ by taking the curve $(t, \tfrac{1}{2}, 0)$ from $t \in [0,1]$, where $(1, \tfrac{1}{2},0)$ is identified with $(1,\tfrac{1}{2}, 1)$ from the permuted identification.
Then, we take the second path $((2-t),\tfrac{1}{2},1)$ from $t \in [1,2]$, which closes this path.
We have the following coordinate system near $C_i$, which we give explicitly for $C_1$,
\[
y = r\cos \theta,\qquad w = r\sin\theta, \qquad (x_1, x_2, x_3) = \begin{cases}
    (t, \tfrac{1}{2} + y,w) & 0 \leq t \leq 1\\
    (2-t, \tfrac{1}{2}+y, 1-w) & 1 \leq  t \leq 2
\end{cases} 
\]
where $t \in \bR/2\bZ$ and $\theta \in [0,\pi]$.
The flat base metric $e$ is given locally as $e = dt^2 + dr^2 + r^2d\theta^2$ for $t \in [0,2)$, $0 < r < \tfrac{1}{4}$, and  $\theta \in [0,\pi)$.
Since the interior of the cube $(0,1)^3$ has full measure in the quotient, the volume of $(B, e)$ is $1$.
We denote $B^\circ := B \setminus \bigsqcup_{i=1}^3 C_i$ to be the regular locus.

We now consider the orbifold $(X, g_0) = (B \times \bS^1, e + ds^2)$ where the circular fiber has length $\ell$, which will be chosen by a smoothness condition later and will be a small parameter.
Near each $C_i \times \bS^1$, we will remove a small tube for $r < 2\rho_0$ for some small $\rho_0 < \frac{1}{8}$, so the boundary will be the three-dimensional torus parametrized by $(t, \theta, s)$. 

Let $V := D^2_{\rho_0} \times \bR/\bZ$ be a closed filled torus with coordinates $\rho, \phi$ on $D^2$ and coordinate $z$ on $\bR/\bZ$.
We consider the product $V \times \bS^1$ and take the identification
\[
(t,r,\theta,s) \mapsto (z,\rho,\phi, s) = (\tfrac{t}{2}, \tfrac{r}{2}, 2\theta, s) \qquad \implies \qquad e = 4(d\rho^2 + dz^2) + \rho^2 d\phi^2.
\]
This map provides a gluing identification from the excised neighborhood of $C_i$ to $V \times \bS^1_\ell$. 

We now define the various regions relevant for the gluing.
Fix some $0 < \rho_0 < \frac{1}{8}$ and for any $0 < a \leq \rho_0$, we define
\[
B(a) := B \setminus \bigcup_{i=1}^3 \{r_i < 2a\},\qquad X(a) := B(a) \times \bS^1.
\]
We define the interior region $X_{\mr{int}} := X(\rho_0)$.
The central core of $V$ where $\rho = 0$ is given by the circle with coordinate $z$.
We first define some parameters which will be used throughout this paper:
\begin{equation}\label{eqn:params}
\begin{split}
&L := N^{-1}, \qquad z_j := jL,\qquad \text{for }0 \leq j < N, \qquad m := \frac{\alpha L}{2},\\
&\alpha \in (0,\tfrac{1}{4}) \quad \text{solves}\quad \alpha^2 \log N = \log 2 -3 \alpha, \qquad \lambda := 6 \pi \alpha, \qquad \text{and}\qquad \ve := \alpha^\frac{1}{8}.
\end{split}
\end{equation}
These constants will be explained further in the gluing sections. 
We will consider the disjoint intervals $I_j := [z_j - m, z_j + m]$.
For each interval, we take small solid ellipsoidal neighborhoods $E_j$ of $I_j$, which are all disjoint. 
In the product with $\bS^1$, we will do surgery on $E_j \times \bS^1$ replacing its interior with $\p E_j \times D^2$ via the identification map
\[
\p E_j \times \bS^1 \ni (p,s) \mapsto (p, e^{2\pi is/\ell}) \in \p E_j \times  \p D^2.
\]
For $Y := \bigsqcup_j \p E_j$, we define the filling region by the gluing
\begin{equation}\label{eqn:Xfil}
X_{\mr{fil}} := \left(\left( V \setminus \bigcup_j \mr{int}(E_j)\right) \times \bS^1_\ell\right) \cup_{Y \times \bS^1_\ell} (Y \times D^2).
\end{equation}
Each filling has boundary given by a three-dimensional torus and contains $N$ two-spheres.
We denote the total space after these surgeries by $M_N$ which is given by
\[
M_N := X_{\mr{int}} \cup \bigsqcup_{i=1}^3 X_{\mr{fil}}^{(i)} \cong \#^{3N-1}(\bS^2 \times \bS^2).
\]
Since the underlying space $B \cong \bS^3$, for $\Omega$ the complement of the $3N$ disjoint balls in $\bS^3$, this surgery realizes
\[
M_N \cong (\Omega \times \bS^1) \cup_{\p \Omega \times \bS^1} (\p \Omega \times D^2) \cong \p (\Omega \times D^2) \cong \#^{3N-1}(\bS^2 \times \bS^2).
\]

We will choose $N^{-1} \ll \ve^2 \ll \ve \ll \rho_0$ and choose the balls $E_j$ to lie in the region $\{\rho < \ve^2\}$.
The region where we will glue the two metrics is given by \begin{equation}\label{eqn:Xgl}
X_{\mr{gl}} := \{\ve^2 \leq \rho \leq \rho_0\} \subset X_{\mr{fil}}.
\end{equation}
By construction, the surgery region lies outside the gluing region, so we have 
\[
X(\ve^2) = X_{\mr{int}} \cup \bigsqcup_{i=1}^3 X_{\mr{gl}}^{(i)} \subset M_N.
\]

\section{Interior metric}

We will consider the metric on $X(\ve^2)$ given by
\[
g_{\mr{int}} := \cG(\alpha F, e+ \alpha H) = e^{2\alpha F}ds^2  + e^{-2\alpha F}(e + \alpha H), \qquad \cG(f, \gamma) := e^{2f}ds^2 + e^{-2f}\gamma.
\]
Here, $F$ is a function on $B^\circ$, and $H$ a symmetric two-tensor. 
For some tensor $T$ near a circle $C_i$, we say $T = O_2(b)$ if $\sum_{j = 0}^2 r^j|\nabla^j_e T|_e \leq Cb$ and $T = o_2(b)$ if $b^{-1} \sum_{j = 0}^2 r^j|\nabla^j_e T|_e$ tends to $0$ uniformly.
This is defined similarly using $g_0$ on the product $X$.
\begin{proposition}\label{prop:interior}
    There exists a pair $(F,H)$ on $B^\circ$ such that for $N \gg 1$, $g_{\mr{int}}$ is a Riemannian metric on $X(\ve^2)$ satisfying $g_{\mr{int}} = g_0 + o(1)$ and $\limsup_{N \to \infty} \cE_\lambda(g_{\mr{int}}) < \frac{1}{3}$.
    On the region $\{\ve^2 \leq \rho \leq \rho_0\}$, $g_{\mr{int}}$ satisfies
    \begin{equation}\label{eqn:gintAsymptotics}
    g_{\mr{int}} =  (2\rho)^{2\alpha}ds^2 + (2\rho)^{-2\alpha}[4(1 - 6\alpha)(d\rho^2 + dz^2) + \rho^2 d\phi^2] + O_2(\alpha \rho^2).
    \end{equation}
\end{proposition}

\begin{proof}
    This ansatz is useful because it simplifies the prescribed Ricci curvature equation as follows.
    \begin{lemma}\label{lem:(F,H)variation}
    Suppose that $g_u := \cG(uF, e + uH)$ is a metric.
    We have
    \begin{equation}\label{eqn:CGualphaH}
    \frac{d}{du}\bigg\vert_{u = 0}\mr{Ric}_{g_u} = c(e + ds^2)\qquad \iff \qquad \begin{cases} -\Delta_e F &= c, \\
    D \mr{Ric}_e[H] &= 2ce.\end{cases}
    \end{equation}
    Furthermore, if in addition, $F - \log r$ extends smoothly across each axis in the double cover, then $c = 6\pi$. 
\end{lemma}
\begin{proof}
For the metric $\cG(f,\gamma)$, let $V := e^{-f} \ps$ be the vertical vector of norm $1$.   
We can compute the Ricci curvature in the $V$ direction and the horizontal directions as
\begin{equation}\label{eqn:RicCG}
\mr{Ric}_{\cG}(V, V) = -e^{2f}\Delta_\gamma f \qquad \text{and}\qquad \mr{Ric}_{\cG}\vert_{TB^\circ} = \mr{Ric}_\gamma - 2 df\otimes df + (\Delta_\gamma f )\gamma 
\end{equation}
and the mixed terms vanish.
    This follows from standard computations of warped products, see, for instance,~\cite{Besse}*{Proposition 9.106}.
    Let $g = \cG(f,\gamma)$ and $g_B = e^{-2f}\gamma$.
    From the warped product formulas for Ricci curvature, we have
    \[
    \mr{Ric}_g(V,V) = -e^{-f}\Delta_{g_B} e^f \qquad \text{and}\qquad \mr{Ric}_g\vert_{TB^\circ}= \mr{Ric}_{g_B} - e^{-f}\mr{Hess}_{g_B}e^f
    \]
    with the mixed terms vanishing.
    The conformal change formulas for the Ricci tensor and Laplacian from $\gamma$ to $g_B$~\cite{Besse}*{1.159} yield~\eqref{eqn:RicCG} since the two Hessian terms cancel. 

    Differentiating equation~\eqref{eqn:RicCG} yields
    \[
    D\mr{Ric}_{e+ ds^2}[H + 2F(ds^2 - e)] = -(\Delta_e F)ds^2  + D \mr{Ric}_e[H] + (\Delta_e F)e
    \]
    which proves~\eqref{eqn:CGualphaH}.

    To compute the constant $c$, we integrate over the region $B(a)$ away from the three singular circles. 
    The outward normal of $B(a)$ is $-\pr$ and each boundary component has area $4\pi a$, so
    \[
    c \mr{Vol}_e(B(a)) = \int_{\p B(a)} \pr F\, dA_e = 3(4\pi a)(\tfrac{1}{2a} + O(1)) \to 6\pi 
    \]
    since $\mr{Vol}_e(B(a)) \to 1$ as $a \downarrow 0$. 
\end{proof}

    We first construct a pair $(F^0, H^0)$ solving~\eqref{eqn:CGualphaH} with $c = 6\pi$ using the Green's function on a torus, which we will then perturb to attain the desired boundary estimates.
    On $\bR^2 /\bZ^2$, let $\Psi$ solve
    \begin{equation}\label{eqn:PsiNorm}
        \Delta \Psi =2\pi (\delta_0 - 1) \qquad \text{and}\qquad \int_0^1 \Psi(t,\tfrac{1}{2})\,dt = 0
    \end{equation}
    where $\delta_0$ is the delta-mass at the origin.
    From the symmetries, $\Psi$ is even in each variable and invariant under interchanging them, so 
    \[
    \Psi(\xi) = \log |\xi| + C_\Psi + O_2(|\xi|^2)
    \]
    for some constant $C_\Psi$.

    Let $\Psi_i(x_1, x_2, x_3) := \Psi(x_{i+1} - \tfrac{1}{2}, x_{i+2})$ and $e_i := e - dx_i^2$ where $i+1, i+2 \in \{1,2,3\}$ are taken modulo $3$. 
    The functions $\Psi_i$ and tensors $e_i$ are invariant under the quotient identifications by construction and the periodicity and symmetries of $\Psi$.
    Therefore, we may define 
    \begin{equation}\label{eqn:FHinitial}
        F^0 := \sum \Psi_i - C_\Psi \qquad  \text{and}\qquad H^0 := 6\left(\sum_i \Psi_i e_i -e\right)
    \end{equation}
    which descend in a well-defined manner from $[0,1]^3$ to $B^\circ$. 
    By~\eqref{eqn:PsiNorm} on $B^\circ$, $-\Delta_e F^0 = 6\pi$. 
    Letting $h_i(u) := dx_i^2 + e^{2u\Psi_i}e_i$, we can again use the warped product formula for Ricci curvature showing
    \[
    \mr{Ric}_{h_i(u)} = -u(\Delta_e \Psi_i)e_i = 2\pi u e_i,
    \]
    whereby taking the sum and differentiating at $u = 0$ shows $D \mr{Ric}_e[H^0] = 6\pi \sum e_i = 12\pi e$.

    Near each circle $C_i$, we want some $H$ so that
    \begin{equation}\label{eqn:Hint}
        F^0 = \log r + q(t) + O_2(r^2) \qquad \text{and}\qquad H = -6(dt^2 + dr^2) + O_2(r^2)
    \end{equation}
    where $q(t)$ is a fixed even function.
    We work near $C_1$ where $q(t) := \Psi(t,\tfrac{1}{2}) + \Psi(t-\tfrac{1}{2}, \tfrac{1}{2})$ and we have local asymptotics of
    \[
    \Psi_1 = \log r + C_\Psi + O_2(r^2),\qquad \Psi_2 = \Psi(t, \tfrac{1}{2}) + O_2(r^2), \qquad \Psi_3 = \Psi(t-\tfrac{1}{2},\tfrac{1}{2}) + O_2(r^2)
    \]
    by evenness of $\Psi$, thus demonstrating the expansion for $F^0$.
    Expanding out $H^0$, we have
    \begin{align*}
        \frac{1}{6}H^0 = &\log r(dr^2 + r^2 d\theta^2) + (q(t) - 1)dt^2 \\ 
        &+ (C_\Psi + \Psi(t - \tfrac{1}{2},\tfrac{1}{2})- 1)dy^2 + (C_\Psi + \Psi(t,\tfrac{1}{2}) - 1)dw^2 + O_2(r^2).
    \end{align*}
    For each $t$, the  coefficients of $dy^2$ and $dw^2$ are constant, so we can eliminate them by altering the coordinates $y$ and $w$.
    Therefore, we set
    \[
        2Q := (C_\Psi+\Psi(t-\tfrac12,\tfrac12)-1)y^2
            + (C_\Psi+\Psi(t,\tfrac12)-1)w^2
    \]
    so that
    \begin{equation}\label{eqn:Hnormal} 
        \tfrac{1}{6} H^0 = \log r(dr^2+r^2d\theta^2) + (q(t)-1)dt^2
        + \nabla^2_{y,w}Q + O_2(r^2). 
    \end{equation} 
    The rescaled variable $R := r^{1 + 3u}$ shows $r^{6u}(dr^2+r^2d\theta^2) = (1+3u)^{-2} dR^2 + R^2 d\theta^2$, so the cone angle is $\pi (1 + 3u)$. 
    Therefore, the $r$ coordinate is singular at $0$, so we can write the singular term of $H^0$ as
    \[
    6 \log r(dr^2 + r^2 d\theta^2) = \frac{d}{du}\bigg\vert_{u=0} r^{6u}(dr^2 + r^2 d\theta^2).
    \]
     Fixing $R$ and differentiating $r = R^{1/(1+3u)}$ give $\p_u r|_{u = 0} = -3r\log r$, so we have
     \[
     \frac{1}{6} (H^0 + \cL_{-3r\log r\p_r}e) = -dr^2 + (q(t)-1)dt^2 +  \nabla^2_{y,w}Q + O_2(r^2).
     \]
    Since $q$ has average zero by~\eqref{eqn:PsiNorm}, we can remove $q(t)dt^2$ by a periodic change of the $t$ coordinate, so we now set 
    \[
        Z := -3\left(r\log r\,\pr + \nabla_{y,w}Q +
        \left(\int_0^t q(s)\,ds - \p_t Q\right)\p_t\right).
    \]
    The $-\p_t Q$ term cancels the mixed terms arising from the $t$-dependence of $\nabla_{y,w} Q$. 
    Since $\p_t^2 Q = O_2(r^2)$, we have from~\eqref{eqn:Hnormal} that
    \[
        H := H^0+\cL_Z e= -6(dt^2+dr^2) + O_2(r^2).
    \]
    Each term is periodic in $t$ and invariant under $(y,w) \mapsto (-y,-w)$, so $Z$ descends to a neighborhood of $C_i$ in $B^\circ$. 
    We defined $Z$ locally near $C_i$, which can be extended to a global vector field on $B^\circ$ by a cutoff.
    Since $D \mr{Ric}_e [\cL_Z e] = \cL_Z \mr{Ric}_e = 0$, we have $D\mr{Ric}_e[H] = D\mr{Ric}_e[H^0] = 12\pi e$ as desired.

    We now must remove the term $q(t)$ to get the desired boundary decay.
    We define $F$ in the $x_i$ coordinates as
    \[
    F := F^0 -\sum_{i=1}^3q(x_i) + 2q(0)
    \]
    which descends to $B^\circ$ since $q$ is even of period $\frac{1}{2}$.
    Near $C_1$, we therefore have $q(x_2) + q(x_3) = 2q(0) + O_2(r^2)$.
    By the cyclic symmetry and the expansion of $F^0$, we obtain
    \begin{equation}\label{eqn:Fint} 
        F = \log r + O_2(r^2) \qquad \text{and}\qquad -\Delta_e F = 6\pi + \sum_{i=1}^3 q''(x_i).
    \end{equation} 
    To estimate the error in the Ricci curvature coming from $q''$, we use the Fourier expansion of $\Psi$,
    \[
    \Psi(t,v) = a_0(v) + \sum_{k=1}^\infty a_k(v) \cos(2\pi k t)
    \]
    and the equation $\Delta \Psi = 2\pi(\delta_0 - 1)$ yields the relations
    \[
    a''_k - 4\pi^2 k^2 a_k = 4\pi \delta_0 \quad \text{on}\quad \bR/\bZ,\;\;k\geq 1
    \]
    and by the evenness and periodicity, we have $a'_k(0^+) = 2\pi$ and $a'_k(\tfrac{1}{2}) = 0$. 
    Thus we may compute $a_k(v) = -\frac{\cosh(2\pi k(v-\tfrac{1}{2}))}{k\sinh(\pi k)}$ for $0 \leq v \leq 1$ and our normalization imposes $a_0(\tfrac{1}{2}) = 0$.
    For $q(t)$, there are no odd Fourier modes and we have
    \[
        q(t) = 2\sum_{j=1}^\infty a_{2j}(\tfrac12)\cos(4\pi j t)
        = -\sum_{j=1}^\infty \frac{\cos(4\pi j t)}{j\sinh(2\pi j)}.
    \]
    Since the coefficients of each cosine term in $q''$ are positive and $\sinh(2\pi j) \geq \frac{1}{3} e^{2\pi j}$, we have
    \begin{equation}\label{eqn:qbound}
        \|q''\|_{L^\infty} = q''(0) = 16 \pi^2 \sum_{j=1}^\infty \frac{j}{\sinh(2\pi j)} <\frac{2\pi}{3}.
    \end{equation} 

    Close to each singular circle $C_i$, we have that $H = O_2(1)$ and $F=\log r+O_2(r^2)$ by~\eqref{eqn:Hint} and~\eqref{eqn:Fint}.
    Since $r \geq 2\ve^2$ in this region, we have $\alpha F = o(1)$ and so $g_{\mr{int}} = g_0 + o(1)$.
    Using $e^{\pm 2\alpha F} = r^{\pm 2\alpha}+O_2(\alpha r^2)$ and substituting $r=2\rho$, $t=2z$ and $\theta = \phi/2$ gives~\eqref{eqn:gintAsymptotics}.

    We have shown that $D\mr{Ric}_e[H] = 12\pi e$ and $-\Delta_e F = 6\pi + \sum_{i=1}^3 q''(x_i)$, so we now must finally show that the non-linear terms in equation~\eqref{eqn:RicCG} are $o(\alpha)$ on $X(\ve^2)$. 
    Close to $C_i$, the expansions of $H$ and $F$ show that 
    \[
    |H| \leq C \qquad \text{and}\qquad |\nabla^j H| + |\nabla^j F| \leq Cr^{-j}\quad j = 1,2.
    \]
    For $\gamma := e + \alpha H$, we can compute the Christoffel symbols (in Cartesian coordinates for $e$) as $\Gamma^k_{ij} = \frac{\alpha}{2} \gamma^{k\ell}(\pari H_{j\ell} + \pj H_{i\ell} -\pell H_{ij})$ and $\Delta_\gamma F = \gamma^{ij} (\p_{ij}F - \Gamma^k_{ij}\pk F)$. 
    Differentiating these and taking products shows that 
    \[
    |\mr{Ric}_\gamma - \alpha D \mr{Ric}_{e}[H]| \leq C\alpha^2 (|H||\nabla^2 H| + |\nabla H|^2) ,\quad |\Delta_\gamma (\alpha F) - \alpha \Delta_e F| \leq C \alpha^2 (|H||\nabla^2 F| + |\nabla H| |\nabla F|). 
    \]
    Since on this region near $C_i$, we have $r \geq 2\ve^2$, both errors contribute $C\alpha^2 r^{-2} \leq C\alpha^2 \ve^{-4} = C \alpha^\frac{3}{2}$ which is $o(\alpha)$.
    Since $\alpha F = o(1)$ and $\alpha^2 |dF|^2 = O(\alpha^2 r^{-2}) = o(\alpha)$, substituting these bounds into equation~\eqref{eqn:RicCG} shows
    \[
    \mr{Ric}_{g_{\mr{int}}} = 12 \pi \alpha e + \alpha \Delta_e F(e - ds^2) + o(\alpha) = \lambda g_{\mr{int}} + \alpha \left(\sum_{i=1}^3 q''(x_i)\right)(ds^2 - e) + o(\alpha).
    \]
    Since $|ds^2 -e|_{\mr{Op}, g_0} = 1$, we conclude $\limsup_{N \to \infty} \cE_\lambda (g_{\mr{int}}) \leq \frac{3 \|q''\|_{L^\infty}}{6\pi} < \frac{1}{3}$ as desired.

\end{proof}

\section{Periodic Schwarzschild filling}\label{sec:MKN}
We now provide a Ricci-flat metric to glue in near each $C_i$.
These metrics are given by the Myers-Korotkin-Nicolai metrics~\cites{Myers,KN} which are periodic versions of the Riemannian Schwarzschild metric.
The main property we require is that their asymptotics match the boundary of the interior metric.

We recall the Riemannian Schwarzschild metric of mass $m > 0$ given by
\begin{equation}\label{eqn:gSch}
g_{\mr{Sch}} := V_m d\sigma^2 + V_m^{-1} dR^2 + R^2 g_{\bS^2},\qquad V_m := 1 - \frac{2m}{R}, \qquad g_{\bS^2} := d\vartheta^2 + \sin^2 \vartheta d\phi^2.
\end{equation}
This defines a smooth, Ricci-flat metric on $\bS^2 \times \bR^2$ which is asymptotic to $\bR^3 \times \bS^1$: $g_{\mr{Sch}} \sim d\sigma^2 + dR^2 + R^2 g_{\bS^2}$ for large $R \gg 1$. 
The metric $g_{\textup{Sch}}$ is defined on $R \geq 2m$, and closes up smoothly if $\sigma$ has period $8\pi m$; see~\cite{solitonks} for the conformal product description of~\eqref{eqn:gSch}.
The metric has alternative coordinates, called the Weyl form~\cite{Weyl}, given by
\begin{equation}\label{eqn:SchCoords}
 \rho := \sqrt{R (R-2m)}\sin \vartheta ,\qquad z := z_j + (R-m)\cos\vartheta , \qquad R := m + \frac{1}{2} \sum_{i=0}^1 \sqrt{\rho^2 + (z - z_j + (-1)^im)^2}
\end{equation}
for some $z_j \in \bR$.
The $\bS^2$ given by $\{R = 2m\}$ projects onto the interval $I_j := [z_j - m , z_j + m]$ along the axis $\{\rho = 0\}$.
In these coordinates, the metric is given by
\begin{equation}\label{eqn:SchWeyl}
\begin{split}
    g_{\mr{Sch}} &:= e^{2U_j} d\sigma^2 + e^{-2U_j}[e^{2k_j}(d\rho^2 + dz^2) + \rho^2 d\phi^2],\\
    U_j(\rho, z) &:=-\frac{1}{2}\int_{z_j-m}^{z_j+m}\frac{dx}{\sqrt{\rho^2 + (z-x)^2}}= \frac{1}{2}\log V_m,\\
    e^{2k_j} &:=\frac{R(R-2m)}{(R-m)^2-m^2\cos^2\vartheta}.
\end{split}
\end{equation}
In the $(\rho, z)$ coordinates, we can consider the line where $\rho = 0$.
The interval $I_j$ onto which the $\bS^2$ given by $\{R = 2m\}$ projects is known as a \textit{rod}.
This construction can be periodized to produce a Schwarzschild model over successive intervals $I_j = [z_j - m, z_j + m]$ for $z_j = jL, j \in \bZ$ and $m = \frac{\alpha L}{2}$ for the constants given in equation~\eqref{eqn:params}.
This was constructed by Myers, and independently by Korotkin-Nicolai~\cites{Myers,KN}.
We refer the reader to~\cite{RP}*{\S 1} and~\cite{Ozu}*{\S 2.3} for more details. 
Let $R_j$ be the Schwarzschild radial component associated to the rod $I_j$. 
On the quotient, we use the lift of $z_j$ nearest to $z$.
By the definition of $\alpha$ from~\eqref{eqn:params}, each rod has length $\alpha L$ and the \textit{gap} between them has length $(1-\alpha)L$, so the total rod length in $\bR/\bZ$ is $2Nm = \alpha$. 
For $\rho > 0$, define the periodic potential $U$ by
\begin{equation}\label{eqn:Udef}
U(\rho, z) := \alpha \log (2\rho) - \frac{1}{2}\int_{\bR}\frac{\mathbf{1}_{I}(x) - \alpha}{\sqrt{\rho^2 + (z-x)^2}}\,dx,\qquad I := \bigcup_{j\in \bZ}I_j
\end{equation}
which converges since $\mathbf{1}_I - \alpha$ is periodic with average $0$, so it has a bounded primitive.
The function $k$ is determined by satisfying the Weyl equations
\begin{equation}\label{eqn:Weyl}
\p_\rho  k = \rho((\p_\rho U)^2 - (\p_z U)^2), \qquad \text{and}\qquad \p_z k = 2\rho \p_\rho U \p_z U.
\end{equation}
The function $U$ is axisymmetric and harmonic, so it satisfies
\[
\p_\rho^2 U + \rho^{-1}\p_\rho U + \p^2_z U = 0.
\] 
Since $U$ is even in $z$, $\p_z k$ is odd and has average $0$ over each period, so $k$ is $L$-periodic. 
Furthermore, $U$ is smooth across the gaps, so $k$ is constant on the gaps, which we normalize to \begin{equation}\label{eqn:kgap}
k(0,z) = 0\quad \text{for}\quad z \not\in I.
\end{equation}
Taking the quotient provides the periodic Schwarzschild metric:
\begin{equation}\label{eqn:gW}
    g_W := e^{2k-2U}(d\rho^2 + dz^2) + e^{-2U}\rho^2 d\phi^2 + e^{2U}ds^2.
\end{equation}

To understand the asymptotics of this metric in the various regions, we first examine how it arises from the Weyl equations~\eqref{eqn:Weyl} using the Green's function on $\bR^2 \times \bS^1$. 
Let $G$ be the Euclidean Green's function on $\bR^2 \times \bR/\bZ$ normalized to $\Delta G = 2\pi \delta_0$ which satisfies $G - \log(2\rho) \to 0$ at infinity. 
After the normalizations by the constant and rescaling,~\cite{FosPeriodic}*{Lemma 3.4} and the removal of the pole give
\begin{equation}\label{eqn:GreenAsymp}
    \begin{split}
        G(\rho, z) + \frac{1}{2\sqrt{\rho^2 + z^2}} \quad \text{extends smoothly across }0\\
        |\p^i(G - \log(2\rho))| \leq C e^{-c\rho},\quad \rho \geq \frac{1}{2},\quad 0 \leq i \leq 2
    \end{split}
\end{equation}
for $\p$ the differentiation in $(\rho, z)$. 
The periodic Schwarzschild potential is equivalently realized by 
    \begin{equation}\label{eqn:UGreen}
    U(\rho, z) = \alpha \log L + \int_{-\frac{\alpha}{2}}^\frac{\alpha}{2}G\bigl(\frac{\rho}{L},\frac{z-z_j}{L}-x\bigr)\,dx.
    \end{equation}
To see this property, we observe that the function $G(\rho, \cdot)$ has average $\log (2 \rho)$, due to harmonicity and the normalization at infinity.
Moreover, integrating the series~\cite{FosPeriodic}*{(3.3)} against $\mathbf{1}_I(z_j+Lx)-\alpha$ over one period produces the integral in~\eqref{eqn:Udef}, whereas the constant terms cancel.
The choice of constant here ensures that the average of $U$ over each period equals $\alpha \log (2\rho)$, by the Fourier series computation of~\cite{FF}*{(57)}.

For $\gamma := e^{2k}(d\rho^2 + dz^2) + \rho^2 d\phi^2$, the Weyl equations for $U$, combined with the formulas for warped product metrics, produce the equations
\[
\Delta_\gamma U = 0\qquad \text{and}\qquad \mr{Ric}_\gamma = 2dU \otimes dU.
\]
Thus, $g_W = \cG(U,\gamma)$ is Ricci-flat by equation~\eqref{eqn:RicCG}.
By~\eqref{eqn:GreenAsymp} and~\eqref{eqn:UGreen},  the difference $U - U_j$ is no longer singular near $I_j$ and attains the same value at the endpoints of each rod.
Following the notation for distorted black holes of Geroch-Hartle~\cite{GHartle} used in~\cite{FF}*{(18),(24)}, we define 
\begin{equation}\label{eqn:bdef}
    b :=  (U-U_j)(0, z_j + m),\qquad \ell := 8\pi m e^{-2b},\qquad \text{and}\qquad \sigma := e^{2b}s.
\end{equation}
In particular, $\sigma$ has period $8\pi m$ matching that of the Schwarzschild metric.
This constant $b$ represents the contribution to each $U_j$ from all the other rods, so $U \approx U_j + b$ and $k \approx k_j$ nearby, so the metric $g_W \approx e^{-2b} g_{\mr{Sch}}$. 
The main summary of this section is the following gluing estimate.
This states that the fillings by the periodic Schwarzschild metrics have uniform diameters, are quantitatively close to the interior metric over the gluing region, and provide the estimates that they are quantitatively flat away from the rods and approximately Schwarzschild near the rods. 
For more exposition on the construction and properties of the Riemannian versions of these metrics we use, see~\cite{Ozu}*{\S 2.3} and~\cite{KRWY}*{\S 4.1--4.2}.
\begin{proposition}\label{prop:fillMeUp}
    For all $N$ sufficiently large, the periodic Schwarzschild metric $g_W$ extends to a smooth Ricci-flat metric on $X_{\mr{fil}}$ satisfying $\sup_{p \in X_{\mr{fil}}} d_{g_W}(p, \p X_{\mr{fil}}) \leq C$ with the following matching estimates:
 \begin{align}
         \text{on }X_{\mr{gl}}&: &&g_W - g_{\mr{int}} = O_2(\alpha \rho^2)  \label{eqn:gWMatching}\\
         \text{outside }\bigcup_{j=0}^{N-1} \{R_j < \ve^2 L\}&:&&e^{k-U} \leq C \max\{\rho, L\}^{-\alpha},\quad \rho(|\p U| + |\p k|) + \rho^2 (|\p^2 U| + |\p^2 k|) = o(1), \label{eqn:gWnearlyFlat}\\ 
         \text{on each }\{R_j \leq  \tfrac{3}{4}L\}&: &&  \sum_{i=0}^2 R_j^i|\nabla^i_{g_{\mr{Sch}}}(e^{2b}g_W - g_{\mr{Sch}})|_{g_{\mr{Sch}}} \leq C \alpha. \label{eqn:gW=gSch}
    \end{align}

\end{proposition}
\begin{proof}
    
    We will examine the expansions of $G$ to compare $g_W$ and $g_{\mr{int}}$ on $X_{\mr{gl}}$.
    Since $k = 0$ on the gaps by our normalization, we start with the estimates near the rods.
     For $\rho \leq \frac{L}{2}$, choose $j$ such that $|z-z_j|\leq\frac{L}{2}$.
     From equation~\eqref{eqn:SchCoords}, we have the bound
    \[
    R_j \leq 2m+ \sqrt{\rho^2 + (z-z_j)^2} \leq (\alpha + \tfrac{1}{\sqrt{2}})L \leq \tfrac{3}{4}L.
    \]
    
    \medskip
    \noindent\textbf{Matching the Schwarzschild metric:} 
    Fix some $j \in \bZ$ and define $\ol{U} := U - U_j - b$ and $\ol{k} = k - k_j$.
    We denote $R = R_j$, and $v = \cos\vartheta$.
    The period $\ell$ is determined by the value of $U - U_j$ at $z_j + m$, so we first estimate its variation near $I_j$.
    On the region $\{\rho, |z-z_j| \leq \tfrac{3}{4}L\}$, taking the difference of equations~\eqref{eqn:SchWeyl} and~\eqref{eqn:UGreen} cancels the pole of $G$.
    Thus, by~\eqref{eqn:GreenAsymp}, the leftover  integrand is smooth and axisymmetric.
    Every derivative in either $\rho$ or $z$ gives an $L^{-1}$.
    Integrating over a length $\alpha$ interval and using~\eqref{eqn:bdef} shows
    \begin{equation}\label{eqn:Uregular}
    b = \alpha \log L + O(\alpha) \qquad \text{and}\qquad L^i |\p^i \ol{U}| \leq C_i \alpha ,\quad i \geq 0.
    \end{equation}

    We now estimate $\ol{k}$ by integrating along the ellipsoids of constant $R$ for $2m < R \leq \tfrac{3}{4}L$. 
    Each such ellipsoid intersects the axis $\{\rho = 0\}$ at $(0,z_j\pm(R-m))$, which lie in the gaps where $\ol{k}$ vanishes by our normalization.
    In the Weyl coordinates \eqref{eqn:SchCoords}, for $|v|<1$, the tangent and normal directions to the constant $R$ ellipsoids are given by
    \[ 
    \p_v = (\p_v\rho) \p_\rho + (\p_v z) \p_z, \qquad R(R-2m) \p_R = \rho ((\p_v z) \p_\rho - (\p_v\rho) \p_z). 
    \]
    Using $\p_v U_j=0$ and $R(R-2m)\p_R U_j=m$ by~\eqref{eqn:SchWeyl}, we compute from~\eqref{eqn:Weyl} $dk - dk_j$ applied to $\p_v$
    \[
        \p_v\ol{k}=(\rho\p_\rho\ol{U})\p_v(U+U_j)+R(R-2m)\p_z\ol{U}\,\p_R(U+U_j),
    \]
    which shows
    \begin{equation}\label{eqn:kbar}
        \p_v \ol{k} = (\rho \p_\rho \ol{U})\p _{v}\ol{U} + (2m + R(R-2m)\p_R \ol{U})\p_z \ol{U}.
        \end{equation}
    We now want to bound $\p_R \ol{U}$ (and higher derivatives) near $R=2m$.
    In this region, we must use the Schwarzschild coordinates since $\p_R \rho = \frac{(R-m) \sqrt{1 - v^2}}{\sqrt{R(R-2m)}}$ blows up for $|v|<1$ as $R\downarrow 2m$, despite $\p_R \ol{U}$ being bounded. 
    We will repeatedly make use of the following property for smooth functions $f$ with $f(0)=0$:
    \begin{equation}\label{eqn:division}
    \frac{f(x)}{x} = \int_0^1 f'(tx)\,dt, \qquad \left\|\frac{f(x)}{x}\right\|_{C^i} \leq \|f'\|_{C^i}.
    \end{equation}
    By the axisymmetry, $\ol{U}$ is even in $x = \rho/L$. 
    Applying this identity to $\p_x\ol{U}$ gives $\p_{x^2}\ol{U} = (2x)^{-1}\p_x\ol{U}$ to be smooth and even.
    Repeating this argument for higher derivatives using~\eqref{eqn:Uregular}, we have $\|\ol{U}\|_{C^k} \leq C_k \alpha$, taking all derivatives with respect to $x^2$ and $(z-z_j)/L$.

    We now want to extend and estimate $\ol{k}$ across the rod as well, which we can bootstrap using its definition from the Weyl equations.
    By equation~\eqref{eqn:SchCoords}, we have
    \[
    x^2 = \frac{R}{L}\left(\frac{R}{L} - \alpha\right) (1 - v^2)\qquad \text{and}\qquad \frac{z-z_j}{L} = \left(\frac{R}{L} - \frac{\alpha}{2}\right)v
    \]
    and both expressions are polynomials in $R/L$ and $v$, with which we will take the $C^k$ norms in what follows.
    Since $\rho\p_\rho = 2x^2 \p_{x^2}$, we bound $\rho\p_\rho\ol{U}$, $\p_v\ol{U}$, $L\p_R\ol{U}$ and $L \p_z \ol{U}$ in the $C^i$ norm by $C_i\alpha$ using the chain rule. 
    Because $2m=\alpha L$ in equation~\eqref{eqn:kbar}, we have
    \[ 
    \|\p_v\ol{k}\|_{C^i} \leq C_i (\alpha^2+(2m+L\alpha)\frac{\alpha}{L}) \leq C_i\alpha^2 
    \]
    whereby integrating from $v=1$ extends $\ol{k}$ smoothly to $R=2m$ with
    \begin{equation}\label{eqn:SchRegular}
    \|\ol{U}\|_{C^i}\leq C_i \alpha\qquad \text{and}\qquad \|\ol{k}\|_{C^i}\leq C_i\alpha^2 ,\quad \text{for}\quad i \geq 0.
    \end{equation}

To determine the metric behavior when the $\sigma$-circle collapses, we evaluate \eqref{eqn:kbar} on the rod.
By equation~\eqref{eqn:SchCoords}, on $\rho = 0$ at $R=2m$, we have $z = z_j + mv$ and equation~\eqref{eqn:kbar} reduces to $\p_v \ol{k} = 2m\p_z \ol{U} = 2\p_v \ol{U}$. 

Since $\ol{U}(2m,1) = 0$ from equation~\eqref{eqn:bdef}, integrating from $v = 1$ gives
    \begin{equation}\label{eqn:SchBoundary}
        \ol{k} = 2\ol{U}\quad \text{on} \quad \{R = 2m\}, \qquad \ol{k} = 0 \quad \text{on}\quad \{v =\pm 1\}.
    \end{equation}
    It remains to prove the metric estimate~\eqref{eqn:gW=gSch} from the bounds on the potentials in~\eqref{eqn:SchRegular}.
    From equations~\eqref{eqn:SchWeyl},~\eqref{eqn:bdef}, and~\eqref{eqn:gW}, the metrics $e^{2b+2\ol{U}}g_W$ and $e^{2\ol{k}}g_{\mr{Sch}}$ agree in the $(\rho,z)$ directions, so we only need to compare the lengths of the two circles.
    The $\sigma$ and $\phi$ circles collapse along $\{R = 2m\}$ and $v=\pm 1$, respectively, so the angular forms $d\sigma$ and $d\phi$ are singular there.
    The $1$-forms $V_m d\sigma$ and $R(1-v^2)d\phi$ are dual to $\p_\sigma$ and $R^{-1}\p_\phi$, so we can express
    \begin{equation}\label{eqn:SchComparison}
        e^{2b + 2\ol{U}}g_W =e^{2\ol{k}}g_{\mr{Sch}}+ \frac{e^{4\ol{U}} - e^{2\ol{k}}}{V_m} (V_m d\sigma)^2 + \frac{1-e^{2\ol{k}}}{1 - v^2}(R(1-v^2)d\phi)^2.
    \end{equation}
    We can control the lengths of the circles.
    By~\eqref{eqn:SchBoundary}, each numerator vanishes when the corresponding circle fiber collapses.
    Since $V_m = \frac{(R/L-\alpha)}{(R/L)}$, we can divide by $R/L-\alpha$ in the first term and by $1-v$ at $v = 1$ (resp.~by $1+v$ at $v = -1$) at the second.
    Using~\eqref{eqn:division} for each term and~\eqref{eqn:SchRegular} gives
    \begin{align*}
    \left\|\frac{e^{4\ol{U}}-e^{2\ol{k}}}{V_m}\right\|_{C^i} &\leq C_i\|e^{4\ol{U}}-e^{2\ol{k}}\|_{C^{i+1}}\leq C_i\alpha,\\
    \left\|\frac{1-e^{2\ol{k}}}{1-v^2}\right\|_{C^i} &\leq C_i\|1-e^{2\ol{k}}\|_{C^{i+2}}\leq C_i\alpha^2.
    \end{align*}
    Therefore, the metric extends smoothly across the collapsing circles. 
     On the annulus $R_0\leq R\leq 2R_0$, the rescaled metric $R_0^{-2}g_{\mr{Sch}}$ in the coordinates $(R/R_0,\sigma/R_0)$ is the Schwarzschild metric of mass $m/R_0$.
     For $R_0 = 2m$, this closes up smoothly at the two-sphere.
     When $4m \leq R_0 \leq 3L/8$, we have $V_m \geq 1/2$ but the period is $8\pi m/R_0$ which may tend to $0$. 
     To understand the metric degeneration, we must lift to the universal cover, following~\cite{Fos}*{proof of Proposition 6.12}, which is
     \begin{equation}\label{eqn:SchCover}
        [1,2] \times \bR \times \bS^2.
    \end{equation}
    Here, the rescaled metrics vary smoothly in $m/R_0 \in [0,\frac{1}{4}]$ and limit to the flat metric as the mass tends to $0$.
    Furthermore, since the covering map is a local isometry, any estimates here descend to the desired annulus for $g_W$.
    By translation invariance, we may assume $|\sigma/R_0| \leq 1$.
     Upstairs on the cover, as on the fixed rescaled annulus for $R_0 = 2m$, the functions $R/R_0, R/L, v$ and the one-forms $V_m\frac{d\sigma}{R_0}, \frac{R}{R_0}(1-v^2)d\phi$ are uniformly bounded in the $C^2$ norms, with respect to the rescaled metric, so these estimates descend to the quotient.
    Since $e^{2\ol{k}- 2\ol{U}} - 1= O(\alpha)$ in $C^2$, we thus have 
    \begin{equation}\label{eqn:SchRescaled}
    \left\| R_0^{-2}(e^{2b}g_W - g_{\mr{Sch}}) \right\|_{C^2(R_0^{-2}g_{\mr{Sch}})} \leq C\alpha.
    \end{equation}
    Rescaling back to the original coordinates gives an $R_0^{-1}$ factor for each derivative, which proves~\eqref{eqn:gW=gSch}.

    We now consider the ellipsoid regions $E_j := \{R_j \leq 3m\}$.
    On the boundary $\p E_j = \{R_j = 3m\}$, we take coordinates $(\vartheta, \phi)$ on $\p E_j$ and $\sqrt{(R_j-2m) /m}$ as the radial coordinate on $D^2$.
    By equation~\eqref{eqn:bdef}, the quantity $\frac{\sigma}{4m} = \frac{2\pi s}{\ell}$ agrees with the corresponding gluing angle in equation~\eqref{eqn:Xfil}.
    Therefore, $g_W$ extends smoothly to $X_{\mr{fil}}$ and is Ricci-flat from~\eqref{eqn:RicCG}, extending over the collapsing circles by continuity.

    \medskip
    \noindent\textbf{Matching the interior metric:} For $\rho \geq \frac{L}{2}$, we integrate the expansion from equation~\eqref{eqn:GreenAsymp} in the definition~\eqref{eqn:UGreen}.
    Firstly, since $(\rho/L)^i e^{-c\rho/L} \leq C_i e^{-c\rho/(2L)}$, we can differentiate equation~\eqref{eqn:UGreen} to bound
    \begin{equation}\label{eqn:UAsymptotics}
    U = \alpha \log(2\rho) + O_2(\alpha e^{-c\rho/L}),
    \end{equation}
    shrinking $c$ if necessary. 
    
    Considering the difference $k - \alpha^2 \log(N\rho)$, from equation~\eqref{eqn:Weyl} we get
    \[
    \rho\p_\rho k - \alpha^2 = (\rho \p_\rho U - \alpha)(\rho \p_\rho U +\alpha) - (\rho \p_z U)^2,\qquad \text{and}\qquad \rho \p_z k = 2(\rho\p_\rho U)(\rho \p_z U)
    \]
    whereby substituting~\eqref{eqn:UAsymptotics} and differentiating shows
    \[
    \rho^i |\p^i(k - \alpha^2\log(N\rho))| \leq C \alpha^2 e^{-c\rho/L},\qquad i = 1,2,
    \]
    again, up to shrinking $c > 0$. 
    
    To compute the constant, we look at $k$ near $\rho = \frac{L}{2}$ and vary $z$ over one period.
    By equation~\eqref{eqn:SchWeyl}, we have
    \[
    e^{-2k_j} = 1 + \frac{m^2 (1-v^2)^2}{\rho^2} = 1 + O(\alpha^2)
    \]
    for $I_j$ the nearest rod, so $R_j \leq 3L/4$ and equation~\eqref{eqn:SchRegular} shows $k = k_j + \ol{k} = O(\alpha^2)$. 
    We can integrate $\p_\rho (k - \alpha^2 \log(N\rho))$ from $L/2$ to $\rho$ to bound
    \[
        |k-\alpha^2\log(N \rho)|
        \leq C\alpha^2 \left(1 + \int_{L/2}^{\rho} \frac{e^{-ct/L}}{t} \,dt \right)\leq C\alpha^2,
    \]
    which, combined with the estimates for the first two derivatives, shows
    \begin{equation}\label{eqn:kAsymptotics}
        k = \alpha^2\log(N\rho) + O_2(\alpha^2),\quad \rho \geq L/2.
    \end{equation}
    
    The growth of $k$ on the gluing region fixes the choice of $\alpha$ in~\eqref{eqn:params}.
    Indeed, since $\alpha$ solves $\alpha^2\log N= \log2 - 3\alpha$, equation~\eqref{eqn:kAsymptotics} gives
    \[
        k = \log 2 - 3\alpha + \alpha^2 \log\rho + O_2(\alpha^2).
    \]
    On $X_{\mr{gl}}$, we have $\rho^2 \geq \ve^4=\alpha^{1/2}$ by~\eqref{eqn:params} and~\eqref{eqn:Xgl}, so $\alpha^2(1+|\log\rho|) + \alpha e^{-c \rho/L} = o(\alpha\rho^2)$.
    Therefore, by~\eqref{eqn:UAsymptotics}, we have
    \begin{equation}\label{eqn:UkMatching}
        U = \alpha \log(2\rho) + o_2(\alpha \rho^2) \qquad \text{and}\qquad e^{2k}=4(1-6\alpha)+ o_2(\alpha \rho^2)
    \end{equation}
    which proves equation~\eqref{eqn:gWMatching}.

    \medskip
    \noindent\textbf{Estimates away from the rods:}

    On the region $\rho \geq L/2$, equations~\eqref{eqn:UAsymptotics} and~\eqref{eqn:kAsymptotics} provide the derivative bounds in~\eqref{eqn:gWnearlyFlat}.
    Since $N^{\alpha^2} \leq 2$ by~\eqref{eqn:params}, we have $e^{k-U} \leq C(N\rho)^{\alpha^2} \rho^{-\alpha} \leq C\max\{\rho, L\}^{-\alpha}$.
    For $\rho \leq L/2$, we choose $j$ such that $|z-z_j|\leq L/2$ and suppose $R_j \geq \ve^2 L$. 
    The Euclidean distance to $I_j$ must be at least $R_j-2m \geq \ve^2 L/2$ for $N$ large by the triangle inequality.
    Thus, differentiating the integral in~\eqref{eqn:SchWeyl} gives
    \[
        L^i|\p^i U_j| \leq \frac{C m L^i}{(\ve^2 L)^{i+1}} \leq C \alpha \ve^{-6}, \qquad 0 \leq i \leq 2.
    \]
    The same bound holds for $U-b$ by~\eqref{eqn:Uregular}, so~\eqref{eqn:Weyl} shows
    $L|\p k|+L^2|\p^2 k| \leq C(\alpha\ve^{-6})^2$.
    Since $R_j$ is increasing in $\rho$, we can integrate this estimate up to $\rho = L/2$, where $k=O(\alpha^2)$.
    Therefore,
    \begin{equation}\label{eqn:Uaway}
    \sum_{i=0}^2 L^i (|\p^i(U-b)| + |\p^i k|) \leq C \alpha \ve^{-6} = o(1).
    \end{equation}
    Since $\rho \leq L/2$ and $e^{-b}\leq CL^{-\alpha}$ by~\eqref{eqn:Uregular}, equation~\eqref{eqn:Uaway} provides~\eqref{eqn:gWnearlyFlat} in this region.

    \medskip
    We finally bound the distance to the boundary of this filling.
    We hold the non-radial variables constant and if $R_j < \ve^2 L$, we consider the curve varying $R_j$ to $R_j=\ve^2 L$.
    We then continue the curve by increasing $\rho$.
    Since $R_i$ increases with $\rho$, we may vary $\rho$ all the way until $\rho_0$.
    For the first part, we bound the length using $e^{-b}\leq CL^{-\alpha}$ and $V_m^{-1/2}\leq 1+\sqrt{2m/(R-2m)}$.
    Thus, from equations~\eqref{eqn:gW=gSch} and~\eqref{eqn:gWnearlyFlat} applied to each part of the curve, we obtain
    \[
        \sup_{p\in X_{\mr{fil}}}d_{g_W}(p,\p X_{\mr{fil}})
        \leq Ce^{-b}\int_{2m}^{\ve^2 L}\frac{dR}{\sqrt{V_m}}+C\int_0^{\rho_0}\rho^{-\alpha}\,d\rho \leq C.
    \]
\end{proof}

\section{Positive Ricci curvature}\label{sec:posRic}

We now consider the periodic Schwarzschild fillings and show how to alter the metric to attain positive Ricci curvature at the scale $\lambda$. 
Let $g_W$ be the Ricci-flat metric from Proposition~\ref{prop:fillMeUp} and we define the metric $g_{\mr{fil}} := g_W + \lambda P$, which we construct to satisfy
\[
\mr{Ric}_{g_W + \lambda P} =\lambda(g_W + \lambda P ) + o(\lambda)
\]
on $\{\rho < \ve^2\}$, and which has $D \mr{Ric}_{g_W}[P] = g_W + o(1)$ as its first-order variation.
The difficulty lies in the fact that $g_W$ has large curvature near the rods.
We therefore glue together two Ricci-curvature increasing variations near each of the regions.
The region near the rods contains almost all the curvature and the metric $g_W \approx e^{-2b}g_{\mr{Sch}}$, and we vary the metric along the Schwarzschild-de Sitter family.
Away from the rods, the metric is approximately flat, so we take a variation by warped products which increases the curvature.

 From equations~\eqref{eqn:params} and~\eqref{eqn:gWMatching}, the perturbation direction which matches $g_{\mr{int}}$ must satisfy
    \[
        P_{\mr{out}} := \frac{g_{\mr{int}} - g_W}{\lambda} = O_2(\rho^2),
        \qquad \ve^2 \leq \rho \leq \rho_0.
    \]
We will construct this $P$ such that $D\mr{Ric}_{g_W}[P] = g_W + o(1)$ over the region $\rho \leq \ve^2$ and glue it to $P_{\mr{out}}$ on $\{\ve^2 \leq \rho \leq \ve\}$.
On this annulus, we will use the Ricci error computation of $g_{\mr{int}}$ from Proposition~\ref{prop:interior}.

\begin{proposition}\label{prop:PosRicci}
    Upon gluing in a periodic Schwarzschild filling at each $C_i$, there is a smooth metric $\tilde{g}_N$ on $M_N$ satisfying
    \begin{equation}
    \tilde{g}_N = \begin{cases}
        g_{\mr{int}} & \text{on }X(\ve),\\
        g_W + \lambda P, & \text{on each }X_{\mr{fil}},
    \end{cases}
    \quad \cE_\lambda(\tilde{g}_N) \leq \cE_\lambda(g_{\mr{int}}) + o(1),\quad \mr{diam}(M_N, \tilde{g}_N) \sim 1.
    \end{equation}
    The estimate $|P|_{g_W} \leq C$ is independent of $N$.
\end{proposition}
\begin{proof}

    We now construct $P$ near and away from the rods.
    In each region, we let $r$ denote the radial coordinate of the model, so $r = e^{-b}R_j$ near each rod  and $r = \rho e^{k-U}$ away from the rods.
    The Schwarzschild and flat variations must each satisfy
    \begin{equation}\label{eqn:DRicPEst}
    D \mr{Ric}_{g_W}[P] = g_W + o(1), \qquad |\nabla^j P| \leq Cr^{2-j},\;\; 0 \leq j \leq 2
    \end{equation}
    where the norms and derivatives are taken with respect to $g_W$.
    Since $\mr{Ric}_{c^2g}=\mr{Ric}_g$ for any constant $c>0$, we have
    \[
    D\mr{Ric}_{c^2g} [c^4P] = c^2 D\mr{Ric}_g[P], \qquad
    |\nabla^j (c^4 P)|_{c^2g} = c^{2-j}|\nabla^j P|_g,
    \]
    so at any point $p$ with $r(p) > 0$, we may take $c = r(p)^{-1}$ and thus we can assume $r(p) = 1$.
    Over regions where $U \approx U_0$ and $k \approx k_0$ are close to constants, $g_W$ is well approximated by a metric product of flat surfaces, which we can label with $\bR^2_{X,Y} \times \bR^2_{Z,S}$ with the flat metric.
    On such a model, we can increase the Ricci curvature by the variation
     \begin{equation}\label{eqn:flatvariation}
     D \mr{Ric}_{g_{\bE}}\left[-\frac{1}{2}(X^2 + Y^2)(dZ^2 + dS^2)\right] = g_{\bE}.
     \end{equation}
     Outside $\bigcup_j\{R_j<\ve^2L\}$, let $r := \rho e^{k-U}$ and set $P := -\frac{1}{2}r^2(e^{2k-2U}dz^2 + e^{2U}ds^2)$. 
    If $U, k$ were constant, then for $\rho > 0$, $\mr{div}P = 0$ and $\mr{tr}P = -r^2$, and $r$ is the radial distance in the $(\rho, \phi)$-plane.
    Since $\nabla^2 r^2$ is twice the metric in the $(\rho,\phi)$ directions,
    \[
        2D\mr{Ric}_{g_W}[P] = -\Delta P + \nabla^2 r^2 = 2g_W.
    \]
    For $\rho(p) > 0$, we can normalize the coordinate vectors at $p$ for $r(p)^{-2} g_W$.
    In the $\rho, z$ directions we obtain $\rho(p) \p_\rho, \rho(p) \p_z$.
     We can freeze $U, k$ at $p$ which only alters the rescaled metric and $r(p)^{-4}P$ by $o(1)$ up to second order at $p$. 
     Indeed, from equation~\eqref{eqn:gWnearlyFlat}, the first and second derivatives of both $U$ and $k$ are $o(1)$ in these coordinates at $p$. 
    Therefore, we can take the flat variation in equation~\eqref{eqn:flatvariation} at $U(p)$ and $k(p)$.
    Since the first variation of the Ricci curvature only involves two derivatives of the metric and the variation, the flat computation gives~\eqref{eqn:DRicPEst} for $\rho(p) > 0$.
    As $P$ is smooth across the gaps, the estimates extend by continuity.

    We now construct $P$ near each rod $I_j$ on $\{R = R_j\leq \ve L\}$ using that in this region, the Myers-Korotkin-Nicolai metric is well approximated by the rescaled Riemannian Schwarzschild metric $e^{-2b}g_{\mr{Sch}}$.
     This model metric arises in a family of metrics, the Schwarzschild-de Sitter metrics, which recover the Ricci-flat Schwarzschild metric at $u = 0$.
     This family is defined by
    \[
    V_{m,u} := 1 - \frac{2m}{R} - \frac{u}{3R}(R^3 - 8m^3)
    \]
    which will have Einstein constant $u$.
    Since $V_{m,u}(2m) = 0$ and $V_{m,u}'(2m) = \frac{1 - 4m^2u}{2m}$, the family
    \[
    g_{\mr{Sch},u} := \frac{V_{m,u}}{(1 - 4m^2u)^2}d\sigma^2 + V_{m,u}^{-1} dR^2 + R^2 g_{\bS^2}
    \]
     extends smoothly across the two-sphere where $\sigma$ has period $8\pi m$ for $u$ near zero and satisfies
     \[
     \mr{Ric}_{g_{\mr{Sch},u}} = u g_{\mr{Sch},u} \qquad \implies \qquad D\mr{Ric}_{g_{\mr{Sch}}}[\dot{g}_{\mr{Sch},0}] = g_{\mr{Sch}}
     \]
     where $\dot{g}_{\mr{Sch},u}$ is the variation given by changing $u$ along the Schwarzschild-de Sitter family.
Both of the Ricci eigenvalues $-(RV_{m,u})''/(2R)$ and $(1-(RV_{m,u})')/R^2$ equal $u$.
Differentiating at $u=0$ and rescaling shows, for $r := e^{-b}R$ and $P := e^{-4b}\dot{g}_{\mr{Sch},0}$,
\[
D\mr{Ric}_{e^{-2b}g_{\mr{Sch}}}[P]=e^{-2b}g_{\mr{Sch}}.
\]
    To bound $P$, we rescale $g_{\mr{Sch},u}$ like before in the proof of~\eqref{eqn:gW=gSch}, so we have parameters $(m/R_0,R_0^2u)$.
    Near the two-sphere, as well as on the universal cover~\eqref{eqn:SchCover}, the rescaled metrics vary smoothly in these parameters when $|R_0^2 u|$ is sufficiently small.
    Thus, we may differentiate with respect to $R_0^2u$ at zero, which shows
    \[
        \|R_0^{-4}\dot{g}_{\mr{Sch},0}\|_{C^2(R_0^{-2}g_{\mr{Sch}})} \leq C.
    \]
    Rescaling by $c = e^b/R_0$, we have $c^4P=R_0^{-4}\dot{g}_{\mr{Sch}, 0}$.
    By~\eqref{eqn:SchRescaled}, approximating $R_0^{-2}g_{\mr{Sch}}$ by $c^2g_W$ changes the first variation of Ricci curvature in the direction $c^4P$ by $O(\alpha)$, so after rescaling back, we conclude the estimate in equation~\eqref{eqn:DRicPEst}.

    We now glue the Schwarzschild and flat variations together along the annulus $\{\ve^2 L \leq R_j\leq \ve L\}$ at the scale $r = e^{-b}R_j$.
    From equation~\eqref{eqn:Uaway}, $U - b$ and $k$ are both $o(1)$ on this annulus.
    Since $\rho \leq R_j$, we have $\rho e^{k-U} \leq Ce^{-b}R_j$, which implies that the flat variation also satisfies the derivative bounds in~\eqref{eqn:DRicPEst} at this scale.

    Over the region $X_{\mr{gl}}$, which includes the annulus $\{\ve^2 \leq \rho \leq \ve\}$, the expansion in equation~\eqref{eqn:UkMatching} shows that $g_W = g_0 + o_2(1)$ and $\rho e^{k-U} = (2+o(1))\rho$.
    Since $P_{\mr{out}} = O_2(\rho^2)$ and the flat perturbation satisfies~\eqref{eqn:DRicPEst}, we have $|\nabla^j P|\leq C\rho^{2-j}$ for $0 \leq j \leq 2$ at the scale $r=\rho$ for both variations. 
    Thus, we can interpolate between them with a cutoff function keeping this decay, up to a constant. 
    
    Using equation~\eqref{eqn:gW=gSch} on the first annulus and the comparison with $g_0$ on the second, the difference of the connection of $g_W$ from its corresponding model connection is $o(r^{-1})$. 
    Therefore, we have $|\nabla r| + r |\nabla^2r| \leq C$ coming from the same estimates on $e^{-2b}g_{\mr{Sch}}$ and $g_0$.

    We can now interpolate between the two perturbations.
    The key property is that if each perturbation satisfies these decay estimates on an annulus where $|\nabla r| + r|\nabla^2 r| \leq C$, then we can interpolate between metrics inducing only a small error in the Ricci curvature. 
    On the annulus $r_1\leq r \leq r_1/\ve$, let $\chi$ be a fixed smooth cutoff in $\log(r/r_1)/ |\log\ve|$ increasing from $0$ to $1$ and constant near the endpoints, which we use to interpolate between the variations across the regions.
    By the product rule and the identity $\nabla^2 \chi = \chi''dr\otimes dr + \chi' \nabla^2r$, we have
    \[
    |D \mr{Ric}_{g_W}[\chi P] - \chi D \mr{Ric}_{g_W}[P]| \leq C(|\nabla \chi ||\nabla P| + |\nabla^2\chi||P|)
    \leq C(r|\chi'| + r^2 |\chi''|)\leq C|\log \ve|^{-1} 
    \]
    which goes to 0.
    Because $r |\nabla\chi| + r^2 |\nabla^2 \chi| \leq C/|\log \ve|$, the product rule also gives $|\nabla^j P|\leq Cr^{2-j}$ for $0\leq j\leq 2$ after interpolation.
    From equations~\eqref{eqn:Uregular} and~\eqref{eqn:gWnearlyFlat}, $r \leq C$ is uniformly bounded.
    Because $\lambda |P|_{g_W}\leq C \lambda r^2 = o(1)$, $\tilde{g}_N$ is a metric for $N$ sufficiently large.
    To control the non-linear error independently of the curvature of $g_W$, we compute the difference of the connections 
    \[
    A^k_{ij} := (\nabla^{g_W + \lambda P} - \nabla^{g_W})^k_{ij} = \frac{\lambda}{2} (g_W + \lambda P)^{k\ell} (\nabla_i P_{j\ell} + \nabla_j P_{i\ell} - \nabla_\ell P_{ij}).
    \]
    Since $g_W$ is Ricci-flat, we can compute
    \[
    (\mr{Ric}_{g_W + \lambda P})_{ij} = \nabla_k A^k_{ij} - \nabla_j A^k_{ik} + A^k_{k\ell} A^\ell_{ij} - A^k_{j\ell} A^\ell_{ik}.
    \]
    Thus, since $(g_W + \lambda P)^{-1} - g_W^{-1} = O(\lambda |P|)$ and $\nabla(g_W + \lambda P)^{-1} = O(\lambda | \nabla P|)$, we have 
    \[
        |\mr{Ric}_{g_W+\lambda P} - \lambda D\mr{Ric}_{g_W} [P]|\leq C\lambda^2 (|P||\nabla^2P|+|\nabla P|^2 ) \leq C \lambda^2 r^2.
    \]
    Since $r \leq C$, the nonlinear error is $o(\lambda)$.
    Finally, because $\lambda^2 |P| = o(\lambda)$, we have
    \[
    \mr{Ric}_{g_W+\lambda P} - \lambda(g_W + \lambda P) = \lambda (D \mr{Ric}_{g_W}[P] - g_W) + o(\lambda).
    \]

    Since both the Schwarzschild and flat variations satisfy~\eqref{eqn:DRicPEst}, their interpolation from the cutoff estimate shows $\mr{Ric}_{\tilde{g}_N} = \lambda\tilde{g}_N + o(\lambda)$ on $\{\rho \leq \ve^2\}$. 
    On the outer annulus $g_W + \lambda P_{\mr{out}} = g_{\mr{int}}$, so
    \[
        \mr{Ric}_{\tilde{g}_N} -  \lambda\tilde{g}_N = \chi(\mr{Ric}_{g_{\mr{int}}} - \lambda g_{\mr{int}}) + o(\lambda).
    \]
    Since $\chi g_{\mr{int}}\leq\tilde{g}_N$, equation~\eqref{eqn:RicError} gives $\cE_\lambda(\tilde{g}_N)\leq\cE_\lambda(g_{\mr{int}})+o(1)$. 
    
    Since $|P| \leq C$ and $\lambda=o(1)$, Proposition~\ref{prop:fillMeUp} bounds the distance to $X_{\mr{int}}$.
    By~\eqref{eqn:bdef} and~\eqref{eqn:Uregular}, $\ell=O(\alpha L^{1-2\alpha})=o(1)$.
    The interior region $B(\rho_0)$ is fixed, so Proposition~\ref{prop:interior} bounds the intrinsic diameter of $X_{\mr{int}}$.
    A uniform lower bound on the diameter is given by some fixed ball contained in $B(\rho_0)$. 
    
\end{proof}
\begin{proof}[Proof of Theorem~\ref{thm:weakCounterExample}]
We rescale $g_N:=\frac{\lambda}{3}\tilde{g}_N$.
By~\eqref{eqn:RicError} and Propositions~\ref{prop:interior} and~\ref{prop:PosRicci}, we have
\[
\|\mr{Ric}_{g_N}-3\|_{L^\infty} = 3\cE_\lambda(\tilde{g}_N)<1\qquad \text{and} \qquad \mr{diam}(M_N,g_N) \sim \sqrt{\lambda} \sim (\log N)^{-1/4} \to 0.
\]
\end{proof}

\bibliography{ref}

\end{document}